\documentclass{amsart}
\usepackage[utf8]{inputenc}
\usepackage{amsmath}
\usepackage{amssymb}
\usepackage{amsthm}
\usepackage{array}
\usepackage[style=numeric,isbn=false,natbib=true,giveninits,maxnames=1000]{biblatex}
\usepackage{commath}
\usepackage{enumitem}
\usepackage{hyperref}
\usepackage{leftindex}
\usepackage{thmtools}
\usepackage{tikz}
\usepackage[dvipsnames]{xcolor}

\calclayout

\makeatletter
\let\thmtools@orig@addtoreset\@addtoreset
\renewcommand*\@addtoreset[2]{%
  \thmtools@orig@addtoreset{#1}{#2}%
  \expandafter\xdef\csname theH#1\endcsname{%
    \expandafter\noexpand\csname theH#2\endcsname.%
    \noexpand\the\noexpand\value{#1}}%
}
\makeatother

\usetikzlibrary{intersections}

\newcommand{\FF}{\mathbb{F}}
\newcommand{\CC}{\mathbb{C}}
\newcommand{\fS}{\mathfrak{S}}
\newcommand{\fut}{\mathfrak{ut}}
\newcommand{\fc}{\mathfrak{c}}
\newcommand{\fn}{\mathfrak{n}}
\newcommand{\fs}{\mathfrak{s}}

\newcommand{\cC}{\mathcal{C}}
\newcommand{\cS}{\mathcal{S}}
\newcommand{\cP}{\mathcal{P}}
\newcommand{\cN}{\mathcal{N}}
\newcommand{\cO}{\mathcal{O}}
\DeclareMathOperator{\UT}{UT}
\DeclareMathOperator{\Arc}{\mathsf{Arc}}
\DeclareMathOperator{\Cr}{\mathsf{Cr}}
\DeclareMathOperator{\Inv}{Inv}
\DeclareMathOperator{\Irr}{Irr}
\DeclareMathOperator{\Span}{span}
\DeclareMathOperator{\Type}{\mathsf{type}}
\DeclareMathOperator{\rank}{rank}

\newcolumntype{C}{>{$}c<{$}}

\theoremstyle{plain}
\newtheorem{theorem}{Theorem}[section]
\newtheorem{proposition}[theorem]{Proposition}
\newtheorem{lemma}[theorem]{Lemma}

\newtheorem{conjecture}[theorem]{Conjecture}

\theoremstyle{definition}
\newtheorem{definition}[theorem]{Definition}
\newtheorem{example}[theorem]{Example}

\theoremstyle{remark}
\newtheorem{remark}[theorem]{Remark}

\title{On asymptotics of unitriangular groups}
\author{Ming Yean Lim}
\date{\today}
\address{Department of Mathematics, University of Michigan, Ann Arbor, MI 48109, USA}
\email{mylim@umich.edu}
\thanks{The author is partially supported by NSF grant DMS-2401114.}

\begin{document}

\begin{abstract}
    In 1995, Isaacs proved that the irreducible representations of the group of $n \times n$ upper unitriangular matrices over $\FF_q$ have $q$-power degrees. In this paper, we study asymptotics of the number of irreducible representations of degree $q^e$ as $q \to \infty$. For large degrees, we show that the leading coefficients involve counting $321$-avoiding permutations with a certain number of inversions. We also give results for small degrees in large characteristic, and propose a conjecture on the asymptotics of the total number of irreducible representations.
\end{abstract}

\maketitle

\section{Introduction}

For an integer $n \ge 1$ and a prime power $q$, we let $\UT_n(q)$ denote the $n \times n$ \emph{upper unitriangular group over $\FF_q$}, consisting of $n \times n$ upper triangular matrices with entries in the finite field $\FF_q$ and $1$s on the diagonal. The unitriangular group $\UT_n(q)$ is an instance of an \emph{$\FF_q$-algebra group}, that is, a group of the form $1 + J$ for a finite-dimensional nilpotent $\FF_q$-algebra $J$. Isaacs \cite{isaacs1995characters} proved that the irreducible complex representations of $\FF_q$-algebra groups have $q$-power degrees. In our case, by a result of Huppert \cite{huppert1992remark}, the character degrees for $\UT_n(q)$ are precisely $q^e$ for $0 \le e \le \mu(n)$, where
\begin{equation*}
    \mu(n) = \left\lfloor \frac{n}{2} \right\rfloor \left\lfloor \frac{n-1}{2} \right\rfloor.
\end{equation*}

In this paper, we study the number $N_{n,e}(q)$ of irreducible representations of $\UT_n(q)$ of degree $q^e$. There are several longstanding conjectures surrounding these counts. In 1974, Lehrer \cite{lehrer1974discrete} conjectured that $N_{n, e}(q)$ is a polynomial in $q$. In 2007, Isaacs \cite{isaacs2007counting} conjectured further that it has nonnegative integer coefficients when expressed as a polynomial in $q-1$. In 2011, Evseev \cite{evseev2011reduction} presented an algorithm to compute, for (many) algebra groups, the number of irreducible representations of each degree. Using this, he verified these conjectures for $n \le 13$. Tables of $N_{n,e}(q)$ for $n \le 13$ can be found in \cite{isaacs2007counting, evseev2011reduction}. Here we do not aim to compute $N_{n,e}(q)$, but rather study its asymptotics as $q \to \infty$.

\subsection{Large degrees}

Explicit formulas for $N_{n,e}(q)$ for the top three degrees were obtained by Le in \cite{le2010counting}. We obtain asymptotics in a significantly larger range of degrees:
\begin{theorem}\label{thm:large_degree}
    Let $n \ge 1$ and $0 \le k \le \frac{m^2}{4}$, where $m = \lceil \frac{n}{2} \rceil$. Then as $q \to \infty$,
    \begin{equation*}
        N_{n, \mu(n)-k}(q) \sim a_{m,k} q^{n-m+k},
    \end{equation*}
    where $a_{m,k}$ is the number of $321$-avoiding permutations in $\fS_m$ with exactly $k$ inversions.
\end{theorem}

This result accounts for the asymptotics of the top $25\%$ of possible degrees. The range for $k$ above guarantees that $a_{m,k} > 0$. See OEIS \cite[\href{https://oeis.org/A140717}{A140717}]{oeis} for the sequence $(a_{m, k})$.

\subsection{Small degrees}

For small degrees, Marberg \cite{marberg2011combinatorial} has computed $N_{n,e}(q)$ for $e \le 8$ and $n > 2e$, improving earlier results of Marjoram \cite{marjoram1999irreducible}. In this direction, we have the following result, which assumes large characteristic:

\begin{theorem}\label{thm:small_degree}
    Let $n \ge 1$ and $1 \le e \le \frac{n}{2}-1$. Then
    \begin{equation*}
        N_{n,e}(q) \underset{n}{\sim} (n-2e-1) q^{n+e-2}.
    \end{equation*}
\end{theorem}

In the statement of the above theorem, we write $f(q) \underset{n}{\sim} g(q)$ to mean that $\lim_q f(q)/g(q) = 1$, where the limit is taken over all prime powers $q = p^k$ with $p \ge n$, as $q \to \infty$. Motivated by the previous theorem, we conjecture that the large characteristic condition is unnecessary:

\begin{conjecture}\label{conj:small_degree}
    Let $n \ge 1$ and $1 \le e \le \frac{n}{2}-1$. Then
    \begin{equation*}
        N_{n,e}(q) \sim (n-2e-1) q^{n+e-2}.
    \end{equation*}
\end{conjecture}

If Lehrer's conjecture holds, then \autoref{conj:small_degree} follows from \autoref{thm:small_degree}. We remark that for intermediate degrees, the asymptotics of $N_{n,e}(q)$ seem more difficult to understand. For example, the degrees of the polynomials $N_{n,e}(q)$ when $n \le 13$ are less well-behaved. See also \autoref{rem:intermediate_degrees}.

\subsection{Arbitrary degree}

Summing $N_{n, e}(q)$ over all $e \ge 0$, we obtain the total number $N_n(q)$ of irreducible representations (equivalently, conjugacy classes) of $\UT_n(q)$. A well-known conjecture attributed to Higman \cite{higman1960enumerating} states that $N_n(q)$ is a polynomial in $q$. Vera-L\'opez and Arregi \cite{vera2003conjugacy} computed $N_n(q)$ for $n \le 13$. More recently, Pak and Soffer \cite{pak2015higman} extended this to $n \le 16$ by counting coadjoint orbits. They also give heuristics suggesting that Higman's conjecture may be false for $n \ge 59$.

There is a gap between the current best upper bound of Soffer \cite{soffer2016upper} and lower bound of Vera-L\'opez and Arregi \cite{vera2003conjugacy} for $N_n(q)$. We propose a conjectural answer and approach to close this gap: Define
\begin{equation*}
    \nu(n) = \left\lfloor \frac{n(n+6)}{12} \right\rfloor \qquad \text{and} \qquad
    K_n = \begin{cases}
        n / \gcd(n, 6) & \text{if } n \neq 7, \\
        8 & \text{if } n = 7.
    \end{cases}
\end{equation*}

We have the lower bound:
\begin{proposition}\label{prop:arbitrary_degree}
    Let $n \ge 1$. Then for any prime power $q$,
    \begin{equation*}
        N_{n}(q) \ge K_n (q-1)^{\nu(n)}.
    \end{equation*}
\end{proposition}

Moreover, we conjecture that the lower bound above is asymptotically sharp:
\begin{conjecture}\label{conj:arbitrary_degree}
    Let $n \ge 1$. Then as $q \to \infty$,
    \begin{equation*}
        N_{n}(q) \sim K_n q^{\nu(n)}.
    \end{equation*}
\end{conjecture}

\autoref{prop:arbitrary_degree} with a coefficient of $1$ in place of $K_n$ was already proven in \cite[Theorem 12]{vera2003conjugacy}. Very recently, Diaconis and Zhong \cite{diaconis2026counting} gave a statistical method to approximate $N_n(q)$. Their findings support the factor of $\frac{1}{12}$ in $\nu(n)$. The definitions of $\nu(n)$ and $K_n$ above arise from considerations in the combinatorics of set partitions. Briefly, $\nu(n)$ is the maximum of a certain statistic on $3$-noncrossing set partitions, and $K_n$ is the number of $3$-noncrossing partitions which attain this maximum. See \autoref{sec:arbitrary_degree} for details. It is readily checked that our $K_n$ agrees with the data from \cite{pak2015higman} for all $n \le 16$.

\subsection{Strategy and outline}

Our approach relies on the supercharacter theory for $\UT_n(q)$ developed by Andr\'e \cite{andre1995basic, andre2002basic} and Yan \cite{yan2001representation}. Supercharacters are particular characters $\xi_\Lambda$ of $\UT_n(q)$, indexed by ($\FF_q$-labeled) set partitions $\Lambda$ of $[n] = \{1,2,\ldots,n\}$. Each irreducible character of $\UT_n(q)$ is a constituent of a unique supercharacter $\xi_\Lambda$. Thus, supercharacters partition the set of irreducible characters of $\UT_n(q)$. Part of our strategy is to bound the number of irreducible constituents of $\xi_\Lambda$ of a given degree, counted without multiplicity. In the cases relevant to the asymptotics, we are able to decompose $\xi_\Lambda$ completely:

\begin{theorem}
    Let $\Lambda \vdash [n]$ be a $3$-noncrossing set partition. Then all irreducible constituents of $\xi_\Lambda$ have the same degree.
\end{theorem}

The precise degree and number of irreducible constituents will be given in \autoref{thm:3_noncrossing_N}. We will later see that the leading coefficients that arise in our asymptotics count certain collections of set partitions of $[n]$.

We also show that if the characteristic $p$ of $\FF_q$ is sufficiently large, then the degrees of the irreducible constituents of $\xi_\Lambda$ cannot be too small (\autoref{prop:minimal_degree_constituent}). Using this, we have the following upper bound on the number of irreducible constituents of arbitrary supercharacters:

\begin{theorem}
    Assume that $p \ge n$ and let $\Lambda \vdash [n]$ be a set partition. Then $\xi_\Lambda$ has at most $q^{m(\Lambda)}$ irreducible constituents.
\end{theorem}

Here $m(\Lambda)$ is the number of maximal chains of $\Lambda$, see \autoref{subsec:3_noncr} for its precise definition. We prove this in \autoref{thm:N_lambda_le}. We also conjecture that the $p \ge n$ hypothesis can be removed, though this will likely require different methods.

We recall the definitions and results on supercharacter theory that we need in the next section. We then prove \autoref{thm:large_degree}, \autoref{thm:small_degree}, and \autoref{prop:arbitrary_degree} in the subsequent sections.

\section{Supercharacter theory}\label{sec:supercharacter_thy}

Throughout this section, we fix an integer $n \ge 1$, a prime $p$, a $p$-power $q$, and a nontrivial linear character $\psi : \FF_q \to \CC^\times$. The supercharacter theory of Andr\'e and Yan provides a useful coarsening of the set of irreducible characters of $\UT_n(q)$ that turns out to be amenable to computation.

\subsection{Definitions}\label{sec:supercharacter_defs}

Our definitions and notation will mostly follow \cite{andre2004hecke, isaacs2007counting, marberg2011combinatorial, marberg2009superinduction}. We write $\fut_n$ for the $\FF_q$-algebra of strictly upper triangular matrices with entries in $\FF_q$, so that $\UT_n(q) = 1 + \fut_n$.

Let $\Lambda$ be a set partition of $[n]$; we denote this by $\Lambda \vdash [n]$. We call the elements of $\Lambda$ its \emph{parts}, and write $\ell(\Lambda)$ for the number of parts of $\Lambda$. For $1 \le i < j \le n$, we say that $(i, j)$ is an \emph{arc} of $\Lambda$ if $i$ and $j$ are consecutive elements in the same part of $\Lambda$, with respect to the usual ordering on $[n]$. We let $\Arc(\Lambda)$ denote the set of arcs of $\Lambda$. Note that $\abs{\Arc(\Lambda)} = n - \ell(\Lambda)$. If $(i,k), (j,l) \in \Arc(\Lambda)$, then we say that $((i,k),(j,l))$ is a \emph{crossing} of $\Lambda$ if $1 \le i < j < k < l \le n$. We let $\Cr(\Lambda) = \{(i,j) \mid ((i,k),(j,l)) \text{ is a crossing of } \Lambda \text{ for some } k, l\}$.

The \emph{standard representation} of $\Lambda \vdash [n]$ is a diagram with vertices $1, \ldots, n$ drawn in order on a horizontal line, and arcs connecting vertices $i$ and $j$ for $(i, j) \in \Arc(\Lambda)$, drawn above the line.

\begin{example}\label{ex:136_25_47}
    Let $\Lambda = \{\{1,3,6\},\{2,5\},\{4,7\}\} \vdash [7]$.
    We have
    \begin{equation*}
        \Arc(\Lambda) = \{(1,3),(2,5),(3,6),(4,7)\} \quad \text{and} \quad
        \Cr(\Lambda) = \{(1,2),(2,3),(2,4),(3,4)\}.
    \end{equation*}
    Its standard representation is shown below, with its crossings highlighted. The colors will be explained below.
    
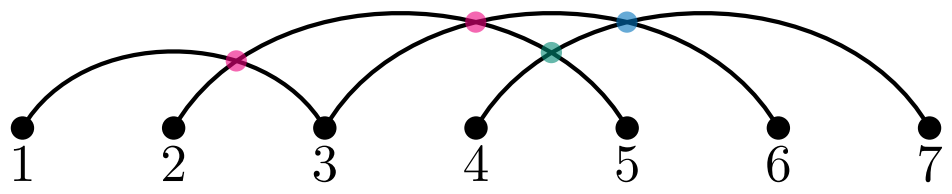
\begin{equation*}
        \begin{tikzpicture}
            \draw[thick, name path=p13] (1,0) to[out=60, in=120] (3,0);
            \draw[thick, name path=p25] (2,0) to[out=60, in=120] (5,0);
            \draw[thick, name path=p36] (3,0) to[out=60, in=120] (6,0);
            \draw[thick, name path=p47] (4,0) to[out=60, in=120] (7,0);
            \foreach \i in {1,...,7} {
                \draw (\i,0) circle (2pt) [fill=black] node[below] {\i};
            }
            \fill[RubineRed, opacity=0.6, name intersections={of=p13 and p25}] (intersection-1) circle (2pt);
            \fill[RubineRed, opacity=0.6, name intersections={of=p25 and p36}] (intersection-1) circle (2pt);
            \fill[PineGreen, opacity=0.6, name intersections={of=p25 and p47}] (intersection-1) circle (2pt);
            \fill[RoyalBlue, opacity=0.6, name intersections={of=p36 and p47}] (intersection-1) circle (2pt);
        \end{tikzpicture}
    \end{equation*}
\end{example}

An \emph{$\FF_q$-labeled set partition of $[n]$} is a set partition $\Lambda \vdash [n]$ together with a labeling of its arcs by elements of $\FF_q^\times$, i.e.~a function $a : \Arc(\Lambda) \to \FF_q^\times$. By abuse of notation, we will omit the labeling and simply say that $\Lambda \vdash [n]$ is an $\FF_q$-labeled set partition.

Let $\Phi^+ = \{(i,j) \mid 1 \le i < j \le n\}$ denote the set of \emph{positive roots}. For $(i, j) \in \Phi^+$, we write $e_{ij}$ for the $n \times n$ matrix with a $1$ in row $i$ and column $j$, and $0$s elsewhere. We say that a subset $\cC \subseteq \Phi^+$ is \emph{closed} if $(i, j), (j, k) \in \cC$ implies that $(i, k) \in \cC$. For a closed subset $\cC \subseteq \Phi^+$, we define its associated \emph{pattern subalgebra} to be
\begin{equation*}
    \fc = \{x \in \fut_n \mid x_{ij} = 0 \text{ for } (i,j) \in \Phi^+ \setminus \cC \},
\end{equation*}
and its \emph{pattern subgroup} to be
\begin{equation*}
    C = 1 + \fc,
\end{equation*}
which is in fact a subgroup of $\UT_n(q)$, generated by the root subgroups corresponding to $\cC$.

Supercharacters are particular characters of $\UT_n(q)$ indexed by $\FF_q$-labeled set partitions of $[n]$: Let $\Lambda \vdash [n]$ be an $\FF_q$-labeled set partition. We let $a_{ij} \in \FF_q^\times$ denote the label of an arc $(i, j)$. Define the subset
\begin{equation*}
    \cN = \Phi^+ \setminus \bigcup_{(i,j) \in \Arc(\Lambda)} \{(i,k) \mid i < k < j \},
\end{equation*}
which is in fact closed (see \cite{andre2004hecke}), and let $\fn, N$ denote the associated pattern subalgebra and subgroup respectively. Define the linear functional $e^* \in \fut_n^*$ by
\begin{equation}\label{eqn:e_star_def}
    e^* = \sum_{(i,j) \in \Arc(\Lambda)} a_{ij} e^*_{ij},
\end{equation}
where $e^*_{ij} \in \fut_n^*$ is given by $e^*_{ij}(x) = x_{ij}$. Define the linear character $\lambda : N = 1 + \fn \to \CC^\times$ by
\begin{equation}\label{eqn:lambda_def}
    \lambda(1 + x) = \psi(e^*(x)) = \prod_{(i,j) \in \Arc(\Lambda)} \psi(a_{ij} x_{ij}).
\end{equation}
The \emph{supercharacter} associated to $\Lambda$ is the induced character $\xi_\Lambda = \lambda^{\UT_n(q)}$. We call the underlying set partition of $\Lambda$ the \emph{shape} of the supercharacter $\xi_\Lambda$.

\begin{remark}
    In Andr\'e's original works, supercharacters were referred to as \emph{basic characters}. The definition we use here agrees with his earlier definition by \cite[Theorem 1]{andre2004hecke}. The first use of the term ``supercharacter'' in the literature in this context appears to be in \cite{arias2004super}, where they credit the term to Carter. Yan's approach to the supercharacter theory of $\UT_n(q)$ was later generalized by Diaconis and Isaacs to arbitrary algebra groups \cite{diaconis2008supercharacters}.
\end{remark}

\subsection{Basic properties}

We now describe the key properties of supercharacters that allow us to study the asymptotics of $N_{n,e}(q)$. The most important among these is:

\begin{theorem}[\protect{\cite[Theorem 1]{andre2002basic}}]\label{thm:andre_partition}
    Let $\chi$ be an irreducible character of $\UT_n(q)$. Then there is a unique $\FF_q$-labeled set partition $\Lambda \vdash [n]$ such that $\chi$ is a constituent of the supercharacter associated to $\Lambda$.
\end{theorem}

As observed in \cite{marberg2011combinatorial}, if two supercharacters have the same shape $\Lambda \vdash [n]$, then they are related by an automorphism of $\UT_n(q)$, hence decompose in the same way. Let $N_{\Lambda, e}(q)$ denote the number of irreducible constituents of degree $q^e$ of any supercharacter of shape $\Lambda$. Since there are $(q-1)^{\abs{\Arc(\Lambda)}}$ possible $\FF_q$-labelings of $\Lambda$, \autoref{thm:andre_partition} implies
\begin{equation}\label{eqn:N_n_e_decomposition}
    N_{n,e}(q) = \sum_{\Lambda \vdash [n]} (q-1)^{\abs{\Arc(\Lambda)}} N_{\Lambda, e}(q).
\end{equation}
Thus, in order to study the asymptotics of $N_{n,e}(q)$, we need to identify the set partitions $\Lambda \vdash [n]$ which contribute, and prove that the rest do not. For the former, results of Marberg \cite{marberg2011combinatorial} allow us to compute $N_{\Lambda, e}(q)$ using Evseev's algorithm, at least when $n$ is small, and hence conjecture the appropriate subset of set partitions. For proofs, we need some results on how supercharacters decompose.

Fix an $\FF_q$-labeled set partition $\Lambda \vdash [n]$ and let $\lambda$ be the linear character of $N$ as in \autoref{sec:supercharacter_defs}. Recall the corresponding closed subset $\cN$, and define $\cS = \cN \cup \Cr(\Lambda)$, which is closed by \cite[Proposition 2]{andre2004hecke}. Let $\fs, S$ denote its associated pattern subalgebra and subgroup respectively. Moreover, it is shown \textit{loc.~cit.}~that $S$ contains $N$ as a normal subgroup. The linear character $\lambda$ is fixed under conjugation by elements of $S$ (see proof of \cite[Corollary 1]{andre2004hecke}), so $\lambda^S \vert_N = [S : N] \lambda$. Let $\phi$ be a constituent of $\lambda^S$. Then $\phi \vert_N$ is a constituent of $\lambda^S \vert_N$, so $\phi \vert_N = \phi(1) \lambda$. It follows by Frobenius reciprocity that the multiplicity of any irreducible constituent $\phi$ of $\lambda^S$ is $\langle \phi, \lambda^S \rangle = \langle \phi \vert_N, \lambda \rangle = \phi(1)$. Hence, $\lambda^S$ decomposes as
\begin{equation}\label{eqn:lambda_S_decomposition}
    \lambda^S = \sum_{\substack{\phi \in \Irr(S) \\ \langle \phi, \lambda^S \rangle > 0}} \phi(1) \phi,
\end{equation}
where $\Irr(S)$ denotes the set of irreducible characters of $S$.

The following result implies that it suffices to understand the irreducible constituents of $\lambda^S$ instead of the supercharacter $\xi_\Lambda = \lambda^{\UT_n(q)}$.
\begin{theorem}[\protect{\cite[Theorem 2]{andre2004hecke}}]\label{thm:irred_constituents_bijection}
    The map $\phi \mapsto \phi^{\UT_n(q)}$ defines a bijection between the set of irreducible constituents of $\lambda^S$ and the set of irreducible constituents of $\xi_\Lambda = \lambda^{\UT_n(q)}$. Moreover, this bijection preserves multiplicities.
\end{theorem}

Thus, $N_{\Lambda, e}(q)$ is the number of irreducible constituents of $\lambda^S$ of degree equal to
\begin{equation*}
    q^{e} [\UT_n(q) : S]^{-1} = q^e \frac{[S:N]}{[\UT_n(q):N]} = q^{e - d(\Lambda) + \abs{\Cr(\Lambda)}},
\end{equation*}
where
\begin{equation*}
    d(\Lambda) = \sum_{(i,j) \in \Arc(\Lambda)} (j - i - 1).
\end{equation*}
In particular, $N_{\Lambda, e}(q) = 0$ if $e < d(\Lambda) - \abs{\Cr(\Lambda)}$. This is not sharp however, that is, the minimum $e \ge 0$ such that $N_{\Lambda, e}(q) \neq 0$ is often greater than $d(\Lambda) - \abs{\Cr(\Lambda)}$. We illustrate this in the next subsection.

\subsection{3-noncrossing partitions}\label{subsec:3_noncr}

We now study a class of set partitions whose supercharacters admit a particularly simple decomposition.

Following \cite{chen2007crossings}, we say that a set partition $\Lambda \vdash [n]$ is \emph{$3$-crossing} if there are $1 \le i < j < k < i' < j' < k' \le n$ such that $(i, i'), (j, j'), (k, k') \in \Arc(\Lambda)$; otherwise it is \emph{$3$-noncrossing}.

For $k \ge 1$, a \emph{$k$-chain} in $\Lambda$ is a sequence $1 \le i_0 < i_1 < \cdots < i_{k+2} \le n$ such that $(i_j, i_{j+2}) \in \Arc(\Lambda)$ for all $0 \le j \le k$. A \emph{maximal chain} in $\Lambda$ is a $k$-chain that cannot be extended to a $(k+1)$-chain. We call $k$ the \emph{length} of the maximal chain. In \autoref{ex:136_25_47}, the maximal chains are highlighted in different colors. Note that maximal chains partition the set of crossings of $\Lambda$, i.e.~every crossing is contained in a unique maximal chain. Define $\Cr_\mathrm{odd}(\Lambda)$ to be the subset of $\Cr(\Lambda)$ consisting of those $(i, j)$ that occur at odd positions in their maximal chain when counted from right to left. More precisely, if $1 \le i_0 < i_1 < \cdots < i_{k+2} \le n$ is a maximal chain in $\Lambda$, then for $0 \le j \le k-1$, $(i_j, i_{j+1}) \in \Cr_\mathrm{odd}(\Lambda)$ if and only if $k-j$ is odd.

\begin{figure}[htb!]
    \begin{minipage}[t]{0.49\linewidth}
        \centering
        \begin{tikzpicture}
            \draw[thick] (1,0) to[out=60, in=120] (4,0);
            \draw[thick] (2,0) to[out=60, in=120] (5,0);
            \draw[thick] (3,0) to[out=60, in=120] (6,0);
            \draw (1,0) circle (2pt) [fill=black] node[below] {$i$};
            \draw (2,0) circle (2pt) [fill=black] node[below] {$j$};
            \draw (3,0) circle (2pt) [fill=black] node[below] {$k$};
            \draw (4,0) circle (2pt) [fill=black] node[below] {$i'$};
            \draw (5,0) circle (2pt) [fill=black] node[below] {$j'$};
            \draw (6,0) circle (2pt) [fill=black] node[below] {$k'$};
        \end{tikzpicture}
        \caption{A $3$-crossing.}
    \end{minipage}
    \begin{minipage}[t]{0.49\linewidth}
        \centering
        \begin{tikzpicture}
            \draw[thick] (1,0) to[out=60, in=120] (3,0);
            \draw[thick] (2,0) to[out=60, in=120] (4,0);
            \draw[thick] (3,0) to[out=60, in=120] (5,0);
            \draw (1,0) circle (2pt) [fill=black] node[below] {$i_0$};
            \draw (2,0) circle (2pt) [fill=black] node[below] {$i_1$};
            \draw (3,0) circle (2pt) [fill=black] node[below] {$i_2$};
            \draw (4,0) circle (2pt) [fill=black] node[below] {$i_3$};
            \draw (5,0) circle (2pt) [fill=black] node[below] {$i_4$};
        \end{tikzpicture}
        \caption{A $2$-chain.}
    \end{minipage}
\end{figure}

Let $m(\Lambda)$ denote the number of maximal chains in $\Lambda$, and let $m_\mathrm{odd}(\Lambda)$ denote the number of those of odd length. The main result of this subsection is:
\begin{theorem}\label{thm:3_noncrossing_N}
    If $\Lambda \vdash [n]$ is a $3$-noncrossing set partition, then
    \begin{equation*}
        N_{\Lambda, e}(q) = \begin{cases}
            q^{m_{\mathrm{odd}}(\Lambda)} & \text{if } e = d(\Lambda) - \abs{\Cr_{\mathrm{odd}}(\Lambda)}, \\
            0 & \text{otherwise}.
        \end{cases}
    \end{equation*}
\end{theorem}

Fix an $\FF_q$-labeled set partition $\Lambda \vdash [n]$. We will continue to use the notation of the previous subsection, with respect to $\Lambda$. Let $\cP = \cN \cup \Cr_\mathrm{odd}(\Lambda)$, which is a closed subset by \cite[Lemma 3]{andre2004hecke}. Let $P$ denote the associated pattern subgroup, so that we have the inclusions $N \le P \le S \le \UT_n(q)$.

\begin{lemma}\label{lem:3_noncrossing_lambda_S}
    If $\Lambda \vdash [n]$ is a $3$-noncrossing $\FF_q$-labeled set partition, then
    \begin{enumerate}[label=(\roman*)]
        \item $\lambda^P$ decomposes as a sum of distinct linear characters;
        \item $\phi \mapsto \phi^S$ defines a map from the set of irreducible constituents of $\lambda^P$ to the set of irreducible constituents of $\lambda^S$; and
        \item the map in (ii) is $[S:P]$-to-$1$ and surjective.
    \end{enumerate}
\end{lemma}
\begin{proof}
    The key observation is that the assumption that $\Lambda$ is $3$-noncrossing implies that $S / N$ is abelian, see also the proof of \cite[Proposition 2]{andre2004hecke}.

    We know that $\lambda$ extends to a linear character $\mu$ on $P$ by the same definition \eqref{eqn:lambda_def}, see the discussion before \cite[Proposition 3]{andre2004hecke}. Thus by Gallagher's theorem \cite[Theorem 11.5]{curtis1981methods}, we have the decomposition
    \begin{equation*}
        \lambda^P = \sum_{\omega \in \Irr(P / N)} \omega(1) \omega \mu = \sum_{\omega \in \Irr(P / N)} \omega \mu
    \end{equation*}
    into irreducible characters, where the second equality follows from $P/N$ being abelian. This proves (i).

    Let $\omega \in \Irr(P/N)$. We need to show that $(\omega \mu)^S$ is irreducible. Since $S/N$ is abelian, $\omega$ can be extended to a linear character $\omega_1$ of $S/N$, see \cite[Corollary 5.5]{isaacs1976character}. By \cite[Corollary 10.20]{curtis1981methods}, $(\omega \mu)^S = \omega_1 \mu^S$. By \cite[Proposition 3]{andre2004hecke}, $\mu^S$ is irreducible, so $\omega_1 \mu^S$ is also irreducible. We thus have the decomposition
    \begin{equation*}
        \lambda^S = \sum_{\omega \in \Irr(P / N)} (\omega \mu)^S
    \end{equation*}
    into (not necessarily distinct) irreducible characters, which proves surjectivity.

    Now $P$ is normal in $S$. By Clifford's theorem \cite[Proposition 11.4]{curtis1981methods}, $\mu^S \vert_P$ decomposes as a sum of $S$-conjugates of $\mu$ with the same multiplicity $\langle \mu, \mu^S \vert_P \rangle = \langle \mu^S, \mu^S \rangle = 1$, so $\mu^S \vert_P$ is a sum of $[S:P]$ distinct linear characters. Let $\phi \in \Irr(P)$ be an irreducible constituent of $\mu^S \vert_P$. Restricting to $N$, we see that $\phi \vert_N$ is a constituent of $\mu^S \vert_N = [S:P] \lambda$. Thus $\phi \vert_N = \lambda$, and by Frobenius reciprocity, $\phi$ is a constituent of $\lambda^P$. We see that the set of irreducible constituents of $\mu^S \vert_P$ coincides with the set of irreducible constituents $\phi$ of $\lambda^P$ such that $\phi^S = \mu^S$. Hence the fiber of $\mu^S$ under the map in (ii) has cardinality $[S : P]$.

    Finally, if $(\omega \mu)^S$ is another irreducible constituent of $\lambda^S$, where $\omega \in \Irr(P/N)$, then the map $\phi \mapsto \omega \phi$ defines a bijection between the fibers of $\mu^S$ and $(\omega \mu)^S$, proving (iii).
\end{proof}

\begin{proof}[Proof of \autoref{thm:3_noncrossing_N}]
    By \autoref{thm:irred_constituents_bijection} and \autoref{lem:3_noncrossing_lambda_S}, the irreducible constituents of $\xi_\Lambda$ all have degree
    \begin{equation*}
        [\UT_n(q) : P] = \frac{[\UT_n(q) : N]}{[P : N]} = q^{d(\Lambda) - \abs{\Cr_\mathrm{odd}(\Lambda)}},
    \end{equation*}
    and there are
    \begin{equation*}
        \frac{[P:N]}{[S:P]} = \frac{q^{\abs{\Cr_\mathrm{odd}(\Lambda)}}}{q^{\abs{\Cr(\Lambda)} - \abs{\Cr_\mathrm{odd}(\Lambda)}}} = q^{2\abs{\Cr_\mathrm{odd}(\Lambda)} - \abs{\Cr(\Lambda)}} = q^{m_\mathrm{odd}(\Lambda)}
    \end{equation*}
    distinct irreducible constituents.
\end{proof}

\begin{remark}
    We follow Andr\'e's \cite{andre2004hecke} terminology for $k$-chains. In \cite{marberg2011combinatorial}, these are referred to as $k$-crossings, but this has a different meaning in the literature \cite{chen2007crossings} consistent with our definition of $3$-crossing. In \cite{andre2004hecke}, $m_\mathrm{odd}(\Lambda)$ is the cardinality of the \emph{derived set} of $\Arc(\Lambda)$.
\end{remark}

\subsection{Coadjoint orbits}

Let $J$ be a finite-dimensional nilpotent $\FF_q$-algebra and $G = 1 + J$ the corresponding algebra group. The group $G$ acts on $J^*$ by the \emph{coadjoint action}
\begin{equation*}
    (x \cdot f)(a) = f(x^{-1} a x).
\end{equation*}
The orbits $\cO \subseteq J^*$ under this action are known as \emph{coadjoint orbits}. These play an important role in Andr\'e's development of supercharacter theory. In this subsection, we use the theory of coadjoint orbits to give a lower bound on the degrees of irreducible constituents of a supercharacter, under the assumption that the characteristic is sufficiently large:

\begin{proposition}\label{prop:minimal_degree_constituent}
    Assume that $p \ge n$. Let $\Lambda \vdash [n]$ be a set partition. If $e < d(\Lambda) - \frac{1}{2}\left(\abs{\Cr(\Lambda)} + m(\Lambda)\right)$, then $N_{\Lambda, e}(q) = 0$.
\end{proposition}

To prove this, we first recall some results \cite{andre1999irreducible} relating coadjoint orbits and irreducible representations. Unless otherwise stated, we assume $p \ge n$ for the rest of this subsection, and continue to fix an $\FF_q$-labeled set partition $\Lambda \vdash [n]$. We define the \emph{truncated logarithm} $\ln : S \to \fs$ by
\begin{equation*}
    \ln(1+x) = \sum_{k=1}^{p-1} (-1)^{k-1}\frac{x^k}{k}.
\end{equation*}
For a coadjoint orbit $\cO \subseteq \fs^*$, we define $\phi_\cO, \chi_\cO : S \to \CC$ by
\begin{align*}
    \phi_\cO(1 + x) &= \frac{1}{\sqrt{\abs{\cO}}} \sum_{f \in \cO} \psi(f(x)), \\
    \chi_\cO(x) &= \phi_\cO(1 + \ln x).
\end{align*}

The relation between coadjoint orbits and irreducible characters in large characteristic is given by the following theorem:
\begin{theorem}[\protect{\cite[Theorem 6.1]{andre1999irreducible}}]
    The map $\cO \mapsto \chi_\cO$ defines a bijection between the coadjoint orbits $\cO \subseteq \fs^*$ and $\Irr(S)$.
\end{theorem}

Recall the definition of $e^*$ from \eqref{eqn:e_star_def}. For $f \in \fs^*$, define the skew-symmetric bilinear form $B_f : \fs \times \fs \to \FF_q$ by $B_f(x, y) = f([x, y]) = f(xy-yx)$. The following lemma is implicit in \cite{andre2004hecke}:

\begin{lemma}\label{lem:e_star_n_s_eq_zero}
    We have $e^*(\fn \fs) = e^*(\fs \fn) = 0$.
\end{lemma}
\begin{proof}
    It suffices to show that if $(r,s) \in \Arc(\Lambda)$, $(i,j) \in \cN$, and $(k,l) \in \cS$, then $e_{rs}^*(e_{ij} e_{kl}) = e_{rs}^*(e_{kl} e_{ij}) = 0$.

    Suppose that $e_{rs}^*(e_{ij} e_{kl}) \neq 0$. Then $r=i<j=k<l=s$. Since $(i, l) \in \Arc(\Lambda)$, we have $(i,j) \notin \cN$, contradiction.

    Finally suppose that $e_{rs}^*(e_{kl} e_{ij}) \neq 0$. Then $r=k<l=i<j=s$. Since $(k, j) \in \Arc(\Lambda)$, we have $(k, l) \notin \cN$, so $(k, l) \in \Cr(\Lambda)$. Thus there is an arc $(l, m)$ for some $m > j$. Then $(i, j) = (l, j) \notin \cN$, contradiction.
\end{proof}

\begin{lemma}\label{lem:lambda_S_eq_sum_chi}
    We have
    \begin{equation*}
        \lambda^S = \sum_{\cO} \chi_\cO(1) \chi_\cO,
    \end{equation*}
    where the sum is over coadjoint orbits $\cO \subseteq \fs^*$ such that for all $f \in \cO$, $f \vert_\fn = e^* \vert_\fn$.
\end{lemma}
\begin{proof}
    We first show that for an arbitrary coadjoint orbit $\cO \subseteq \fs^*$, if some $f \in \cO$ satisfies $f \vert_\fn = e^* \vert_\fn$, then all $f \in \cO$ satisfy $f \vert_\fn = e^* \vert_\fn$. To see this, it suffices to show that $e^*(x^{-1}a x) = e^*(a)$ for all $x \in S$ and $a \in \fn$. By the proof of \cite[Proposition 2]{andre2004hecke}, we have $x^{-1} a \in \fn$. Write $x = 1 + y$, $y \in \fs$. Then by \autoref{lem:e_star_n_s_eq_zero},
    \begin{align*}
        e^*(x^{-1}a x)
        &= e^*(x^{-1}a) + e^*((x^{-1}a) y) = e^*(x^{-1}a) \\
        &= e^*(x^{-1}a) + e^*(y (x^{-1}a)) = e^*(x (x^{-1}a)) = e^*(a),
    \end{align*}
    as claimed.

    Now let $\cO \subseteq \fs^*$ be a coadjoint orbit satisfying the property of the lemma. We claim that $\chi_\cO \vert_N = \sqrt{\abs{\cO}} \lambda$. For $a \in \fn$, we have
    \begin{equation*}
        \chi_\cO(1 + a)
        = \frac{1}{\sqrt{\abs{\cO}}} \sum_{f \in \cO} \psi(f(\ln (1+a)))
        = \frac{1}{\sqrt{\abs{\cO}}} \sum_{f \in \cO} \psi(e^*(a))
        = \sqrt{\abs{\cO}} \lambda(1+a)
    \end{equation*}
    since $\ln(1+a) - a \in \fn^2$ and $e^*(\fn^2) = 0$ by \autoref{lem:e_star_n_s_eq_zero}. Thus by Frobenius reciprocity, $\langle \chi_\cO, \lambda^S \rangle = \langle \chi_\cO \vert_N, \lambda \rangle = \sqrt{\abs{\cO}} = \chi_\cO(1)$. We now compare degrees:
    \begin{equation*}
        \sum_{\cO} \chi_\cO(1)^2
        = \sum_{\cO} \abs{\cO}
        = \# \{f \in \fs^* \mid f \vert_\fn = e^* \vert_\fn \}
        = q^{\abs{\Cr(\Lambda)}} = \lambda^S(1),
    \end{equation*}
    where the sum is over coadjoint orbits such that there is some $f \in \cO$ with $f \vert_\fn = e^* \vert_\fn$. The result follows.
\end{proof}

\begin{lemma}[\protect{\cite[Proposition 2.1]{andre1999irreducible}}]\label{lem:deg_chi_eq}
    Let $\cO \subseteq \fs^*$ be a coadjoint orbit and let $f \in \cO$. Then $\chi_\cO(1) = \sqrt{\abs{\cO}} = q^{\frac{1}{2} \rank B_f}$.
\end{lemma}

\begin{lemma}\label{lem:rank_ge}
    For $f \in \fs^*$ with $f \vert_\fn = e^* \vert_\fn$, we have $\rank B_f \ge \abs{\Cr(\Lambda)} - m(\Lambda)$.
\end{lemma}
\begin{proof}
    Note that $\abs{\Cr(\Lambda)} - m(\Lambda)$ is equal to the number of $2$-chains in $\Lambda$. For a $2$-chain $x = (i_0 < i_1 < i_2 < i_3 < i_4)$ in $\Lambda$, we write $x_1 = (i_0, i_1)$ and $x_2 = (i_1, i_2)$ for the crossings involved, so that $x_1, x_2 \in \Cr(\Lambda)$. We also write $i_k(x) = i_k$ for $0 \le k \le 4$.

    It suffices to construct a submatrix of $(B_f(e_u, e_v))_{u, v \in \cS}$ of rank $\abs{\Cr(\Lambda)} - m(\Lambda)$. For two $2$-chains $x$ and $y$ of $\Lambda$, let $M_{xy} = B_f(e_{x_1}, e_{y_2})$. This defines a submatrix $M$ of $B_f$.

    We claim that $M_{xy} \neq 0$ implies that $x = y$ or $i_2(x) > i_2(y)$. Assume that $M_{xy} \neq 0$. Then either $f(e_{x_1} e_{y_2}) \neq 0$ or $f(e_{y_2} e_{x_1}) \neq 0$. In the first case, we have $i_1(x) = i_1(y)$ and $(i_0(x), i_2(y)) \in \Arc(\Lambda) \cup \Cr(\Lambda)$. If $(i_0(x), i_2(y)) \in \Arc(\Lambda)$, then $i_2(x) = i_2(y)$, so $x = y$. Otherwise if $(i_0(x), i_2(y)) \in \Cr(\Lambda)$, then $i_2(x) > i_2(y)$ as required. In the second case, we have $i_2(y) = i_0(x) < i_2(x)$ as required. This proves the claim.

    Thus, $M$ is lower triangular if we order $2$-chains $x$ of $\Lambda$ by $i_2(x)$. Moreover, $M_{xx} = a_{i_0(x), i_2(x)} \in \FF_q^\times$. Thus $M$ has full rank, as desired.
\end{proof}

\begin{proof}[Proof of \autoref{prop:minimal_degree_constituent}]
    By \autoref{thm:irred_constituents_bijection}, an irreducible constituent of the supercharacter $\xi_\Lambda$ is of the form $(\chi_\cO)^{\UT_n(q)}$, where $\cO$ is as in \autoref{lem:lambda_S_eq_sum_chi}. Thus by \autoref{lem:deg_chi_eq} and \autoref{lem:rank_ge},
    \begin{equation*}
        (\chi_\cO)^{\UT_n(q)}(1) = q^{d(\Lambda) - \abs{\Cr(\Lambda)}} \chi_\cO(1) \ge q^{d(\Lambda) - \abs{\Cr(\Lambda)} + \frac{1}{2}\left(\abs{\Cr(\Lambda)} - m(\Lambda)\right)} = q^{d(\Lambda) - \frac{1}{2}\left(\abs{\Cr(\Lambda)} + m(\Lambda)\right)},
    \end{equation*}
    as required.
\end{proof}

In the proof of \autoref{lem:3_noncrossing_lambda_S}, we have seen a distinguished irreducible constituent $\mu^S$ of $\lambda^S$, arising from the coadjoint orbit containing $e^*$ \cite[Proposition 3]{andre2004hecke}. We caution that in general, $\mu^S$ is \emph{not} the smallest-degree irreducible constituent of $\lambda^S$, even if $p \ge n$, as the next example shows:
\begin{example}
    For $\Lambda = \{\{1,4,6,9\},\{2,5,8\},\{3,7\}\} \vdash [9]$, we compute using Evseev's algorithm and \cite{marberg2011combinatorial} that
    \begin{equation*}
        N_{\Lambda, e}(q) = \begin{cases}
            q^3 - q^2 &\text{if } e = 6, \\
            q^2 - q + 1 &\text{if } e = 7, \\
            0 &\text{otherwise}.
        \end{cases}
    \end{equation*}
    On the other hand, the degree of $\mu^{\UT_9(q)}$ is $q^e$, where $e = d(\Lambda) - \abs{\Cr_\mathrm{odd}(\Lambda)} = 12 - 5 = 7$.
\end{example}

Define $N_\Lambda(q)$ to be the number of irreducible constituents of a supercharacter of shape $\Lambda$, so that
\begin{equation*}
    N_\Lambda(q) = \sum_{e \ge 0} N_{\Lambda, e}(q).
\end{equation*}
We can now give an upper bound for this in large characteristic:
\begin{theorem}\label{thm:N_lambda_le}
    Assume that $p \ge n$. For any set partition $\Lambda \vdash [n]$, we have $N_{\Lambda}(q) \le q^{m(\Lambda)}$.
\end{theorem}
\begin{proof}
    By \autoref{lem:lambda_S_eq_sum_chi}, \autoref{lem:deg_chi_eq}, and \autoref{lem:rank_ge}, we have
    \begin{equation*}
        N_\Lambda(q) \cdot q^{\abs{\Cr(\Lambda)} - m(\Lambda)} \le q^{\abs{\Cr(\Lambda)}}.
    \end{equation*}
    The result follows.
\end{proof}

We end this section by conjecturing that the $p \ge n$ hypothesis in \autoref{prop:minimal_degree_constituent} can be omitted:

\begin{conjecture}\label{conj:minimal_degree_constituent}
    Let $\Lambda \vdash [n]$ be a set partition. If $e < d(\Lambda) - \frac{1}{2}(\abs{\Cr(\Lambda)} + m(\Lambda))$, then $N_{\Lambda, e}(q) = 0$.
\end{conjecture}

\section{Large degrees}\label{sec:large_deg}

In this section, we prove \autoref{thm:large_degree}. Fix $n \ge 1$ and let $m = \left\lceil \frac{n}{2} \right\rceil$ as in the statement of the theorem. We shall identify the set partitions $\Lambda \vdash [n]$ which contribute to the asymptotics in \eqref{eqn:N_n_e_decomposition}.
\begin{definition}
    A \emph{balanced matching} is a set partition $\Lambda \vdash [n]$ such that
    \begin{enumerate}[label=(\alph*)]
        \item if $n=2m$ is even, then for all parts $\lambda \in \Lambda$, $\lambda = \{i, j\}$ for some $i \le m$ and $j > m$;
        \item if $n=2m-1$ is odd, then for all parts $\lambda \in \Lambda$, one of the following holds:
        \begin{enumerate}[label=(\roman*)]
            \item $\lambda = \{i,j\}$ for some $i < m$ and $j > m$; or
            \item $\lambda = \{m\}$; or
            \item $\lambda = \{i,m,j\}$ for some $i < m$ and $j > m$.
        \end{enumerate}
    \end{enumerate}
\end{definition}

We associate a permutation $\sigma \in \fS_m$ to each balanced matching $\Lambda \vdash [n]$ as follows: For $1 \le i \le m$, if there is some $j \in [n]$ such that $(i, j) \in \Arc(\Lambda)$, we set $\sigma(i)=n+1-j$. If no such $j$ exists, then $i = m$, and we set $\sigma(m) = m$. Note that
\begin{equation}\label{eqn:arcs_of_balanced_matching}
    \Arc(\Lambda) = \{(i, n+1-\sigma(i)) \mid 1 \le i \le m, i \neq n+1 - \sigma(i)\},
\end{equation}
so that we have a bijection between balanced matchings of $[n]$ and permutations in $\fS_m$.

\begin{example}
    $\Lambda_1 = \{\{1,6\},\{2,4,7\},\{3,5\}\}$ and $\Lambda_2 = \{\{1,7\},\{2,5\},\{3,6\},\{4,8\}\}$ are balanced matchings with the same associated permutation $\sigma = 2431 \in \fS_4$, written in one-line notation. We draw the standard representation of $\Lambda_2$ below. Upon rearranging the vertices, we obtain a braid diagram of $\sigma$.
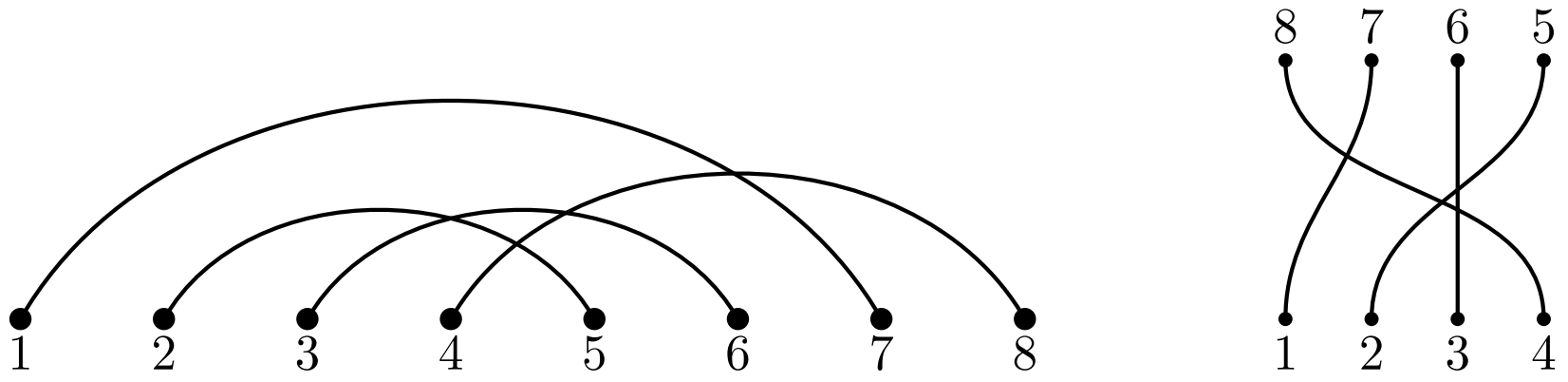
    \begin{equation*}
        \begin{tikzpicture}
            \draw[thick] (1,0) to[out=60, in=120] (7,0);
            \draw[thick] (2,0) to[out=60, in=120] (5,0);
            \draw[thick] (3,0) to[out=60, in=120] (6,0);
            \draw[thick] (4,0) to[out=60, in=120] (8,0);
            \foreach \i in {1,...,8} {
                \draw (\i,0) circle (2pt) [fill=black] node[below] {\i};
            }
        \end{tikzpicture}
        \qquad\qquad
        \begin{tikzpicture}[scale=0.6]
            \draw[thick] (1, 0) to[out=90, in=270] (2, 3);
            \draw[thick] (2, 0) to[out=90, in=270] (4, 3);
            \draw[thick] (3, 0) to[out=90, in=270] (3, 3);
            \draw[thick] (4, 0) to[out=90, in=270] (1, 3);
            \foreach \i[evaluate={\j=int(9-\i)}] in {1,...,4} {
                \draw (\i, 0) circle (2pt) [fill=black] node[below] {$\i$};
                \draw (\i, 3) circle (2pt) [fill=black] node[above] {$\j$};
            }
        \end{tikzpicture}
    \end{equation*}
\end{example}

The next lemma characterizes balanced matchings:
\begin{lemma}\label{lem:balanced_matching_characterization}
    Let $\Lambda \vdash [n]$ be a set partition. Then $d(\Lambda) \le \ell(\Lambda) + \mu(n) - m$, with equality if and only if $\Lambda$ is a balanced matching.
\end{lemma}
\begin{proof}
    We have
    \begin{align*}
        d(\Lambda) - \ell(\Lambda)
        &= \sum_{(i, j) \in \Arc(\Lambda)} (j - i - 1)  - \ell(\Lambda)
        = \sum_{(i, j) \in \Arc(\Lambda)} (j - i) - \abs{\Arc(\Lambda)} - \ell(\Lambda) \\
        &= \sum_{\lambda \in \Lambda} (\max \lambda - \min \lambda)  - n.
    \end{align*}
    For $i \in [n]$, let $\lambda_i \in \Lambda$ denote the unique part containing $i$. Define
    \begin{gather*}
        A(\Lambda) = \{i \in [n] \mid \lambda_i \neq \{i\} \text{ and } \max \lambda_i = i\}, \\
        B(\Lambda) = \{i \in [n] \mid \lambda_i \neq \{i\} \text{ and } \min \lambda_i = i\}.
    \end{gather*}
    Then $A(\Lambda)$ and $B(\Lambda)$ are disjoint subsets of $[n]$ with the same cardinality, and
    \begin{equation*}
        \sum_{\lambda \in \Lambda} \max \lambda - \min \lambda
        = \sum A(\Lambda) - \sum B(\Lambda).
    \end{equation*}

    Consider the problem of maximizing
    \begin{equation}\label{eqn:sum_sub_sum}
        \sum A - \sum B
    \end{equation}
    over subsets $A, B \subseteq [n]$ such that
    \begin{equation}\label{eqn:constraints}
        A \cap B = \emptyset \qquad\text{and}\qquad \abs{A} = \abs{B}.
    \end{equation}
    Let $A, B$ be such that \eqref{eqn:sum_sub_sum} is maximized subject to the constraints \eqref{eqn:constraints}. It is not hard to show that
    \begin{equation*}
        A = \{m+1,\ldots,n\} \qquad\text{ and }\qquad B = \{1, \ldots, n-m\}.
    \end{equation*}
    To see this, note that $\abs{A} \le \lfloor n/2 \rfloor = n-m$. If $\abs{A} < n-m$, then $\abs{[n] \setminus (A \cup B)} = n - 2\abs{A} \ge 2m-n+2 \ge 2$. Let $i, j \in [n] \setminus (A \cup B)$ be such that $i > j$. Then replacing $A$ and $B$ by $A \cup \{i\}$ and $B \cup \{j\}$ respectively gives a larger value for $\sum A - \sum B$. Thus $\abs{A} = \abs{B} = n-m$. If there are $i \in A$ and $j \in [n] \setminus A$ such that $i < j$, then by replacing $i$ by $j$ in $A$ (and $j$ by $i$ in $B$ if $j \in B$), we get a larger value for $\sum A - \sum B$. This proves the claim, giving a maximum of
    \begin{equation*}
        \sum A - \sum B
        = ((m+1) + \cdots + n) - (1 + \cdots + (n-m))
        = (n-m)m.
    \end{equation*}
    Hence,
    \begin{equation*}
        d(\Lambda) - \ell(\Lambda) \le (n-m)m - n = (n-m)(m-1) - m = \mu(n) - m,
    \end{equation*}
    with equality if and only if $A(\Lambda) = \{m+1, \ldots, n\}$ and $B(\Lambda) = \{1, \ldots, n-m\}$. This holds if and only if $\Lambda$ is a balanced matching.
\end{proof}

In the case where $n$ is even, we see that crossings of a balanced matching $\Lambda$ correspond to inversions of its associated permutation $\sigma$. More generally,
\begin{lemma}\label{lem:balanced_matching_cr}
    Let $\Lambda \vdash [n]$ be a balanced matching with associated permutation $\sigma \in \fS_m$. Then $\abs{\Cr(\Lambda)} = \ell(\Lambda) + \ell(\sigma) - m$, where $\ell(\sigma)$ denotes the number of inversions of $\sigma$.
\end{lemma}
\begin{proof}
    Let $\Inv(\sigma) = \{(i, j) \mid 1 \le i < j \le m, \sigma(i) > \sigma(j)\}$ denote the set of inversions of $\sigma$. We claim that
    \begin{equation}\label{eqn:cr_eq_inv}
        \Cr(\Lambda) = \Inv(\sigma) \setminus \{(i, j) \mid 1 \le i < j = m = n+1-\sigma(i)\}.
    \end{equation}

    Let $(i, j) \in \Cr(\Lambda)$. Then $j \le m$, and $i < j < n+1-\sigma(i) < n+1-\sigma(j)$, so $(i, j) \in \Inv(\sigma)$. For the reverse inclusion, let $(i, j) \in \Inv(\sigma)$. Note that $j \neq n+1-\sigma(j)$, otherwise $j = \sigma(j) = m$, but then $(i, j)$ is not an inversion. Thus by \eqref{eqn:arcs_of_balanced_matching}, $(i, n+1-\sigma(i)), (j, n+1-\sigma(j)) \in \Arc(\Lambda)$. We have
    \begin{equation*}
        i < j \le m \le n+1-\sigma(i) < n+1-\sigma(j).
    \end{equation*}
    If $j < n+1 - \sigma(i)$, then $(i, j) \in \Cr(\Lambda)$. Otherwise, $j = m = n+1 - \sigma(i)$. This proves \eqref{eqn:cr_eq_inv}.

    Note that for a balanced matching $\Lambda \vdash [n]$,
    \begin{equation*}
        \ell(\Lambda) = \begin{cases}
            m-1 &\text{if } \abs{\lambda_m} = 3, \\
            m &\text{otherwise,}
        \end{cases}
    \end{equation*}
    where $\lambda_m \in \Lambda$ is the part containing $m$. In the first case, $n = 2m-1$ must be odd.

    On the other hand, there is a pair $(i, j)$ with $1 \le i < j = m = n+1 - \sigma(i)$ if and only if $n$ is odd and $\sigma(m) \neq m$. This happens if and only if $\abs{\lambda_m}= 3$. Comparing cardinalities in \eqref{eqn:cr_eq_inv} then gives the result.
\end{proof}

The following lemma together with \eqref{eqn:N_n_e_decomposition} implies \autoref{thm:large_degree}.
\begin{lemma}\label{lem:large_degree_bound}
    Let $\Lambda \vdash [n]$ be a set partition. Then for $k \ge 0$,
    \begin{enumerate}[label=(\roman*)]
        \item if $\Lambda$ is a balanced matching associated to a $321$-avoiding permutation $\sigma$ with $k$ inversions, then $N_{\Lambda, \mu(n)-k}(q) = q^{\ell(\Lambda)+k-m}$;
        \item otherwise, $N_{\Lambda, \mu(n)-k}(q) \le q^{\ell(\Lambda)+k-m-1}$.
    \end{enumerate}
\end{lemma}
\begin{proof}
    Recall the definitions of $N$, $S$, and $\lambda$ in \autoref{sec:supercharacter_thy}. By \autoref{thm:irred_constituents_bijection}, $N_{\Lambda, \mu(n) - k}(q)$ is the number of irreducible constituents of $\lambda^S$ of degree $q^f$, where $f = \mu(n) - k - d(\Lambda) + \abs{\Cr(\Lambda)}$.

    If $f < 0$, then $N_{\Lambda, \mu(n) - k}(q) = 0$. In this case, if $\Lambda$ is a balanced matching with associated permutation $\sigma \in \fS_m$, then the previous two lemmas imply that $f = \ell(\sigma) - k$, so $\sigma$ does not have $k$ inversions, and we are in case (ii).

    Now assume that $f \ge 0$. Suppose that $f > 0$ or $\Lambda$ is not a balanced matching, so that we are again in case (ii). By \eqref{eqn:lambda_S_decomposition}, $q^{2f} N_{\Lambda, \mu(n)-k}(q) \le \lambda^S(1) = q^{\abs{\Cr(\Lambda)}}$. It suffices to show that $\abs{\Cr(\Lambda)} - 2f < \ell(\Lambda)+k-m$. By using the definition of $f$ and rearranging, this is equivalent to $d(\Lambda) < \ell(\Lambda)+\mu(n)-m+f$, which holds by \autoref{lem:balanced_matching_characterization}.

    For the remainder of the proof, we assume that $f = 0$ and $\Lambda$ is a balanced matching with associated permutation $\sigma \in \fS_m$. Since $f = 0$, we have $\ell(\sigma) = k$ and $\mu(n) - k = d(\Lambda) - \abs{\Cr(\Lambda)}$. If $\sigma$ is $321$-avoiding, then we are in case (i). Moreover, $\Lambda$ is $3$-noncrossing and does not have $2$-chains. Hence, \autoref{thm:3_noncrossing_N} and \autoref{lem:balanced_matching_cr} imply that $N_{\Lambda, \mu(n)-k}(q) = q^{\abs{\Cr(\Lambda)}} = q^{\ell(\Lambda)+k-m}$.

    Suppose that $\sigma$ is not $321$-avoiding. Then we are in case (ii). Either $\Lambda$ is $3$-crossing or it has a $2$-chain. Suppose that $\Lambda$ is $3$-crossing. Define a map
    \begin{equation*}
        \{ \phi \in \Irr(S) \mid \langle \phi, \lambda^S \rangle > 0 \text{ and } \phi(1) = 1 \} \to \Irr(\FF_q)^{\Cr(\Lambda)}
    \end{equation*}
    by $\phi \mapsto (\phi_{ij})_{(i,j) \in \Cr(\Lambda)}$, where $\phi_{ij}(x) = \phi(1 + x e_{ij})$. This map is injective. Indeed by Frobenius reciprocity, $\phi \in \Irr(S)$ is in the domain if and only if $\phi \vert_N = \lambda$. Since $S$ is generated by $N$ and $1 + \FF_q e_{ij}$ for $(i, j) \in \Cr(\Lambda)$, we see that $\phi$ is determined by $\phi \vert_N$ and $\phi_{ij}$ for $(i, j) \in \Cr(\Lambda)$. If $1 \le a < b < c < a' < b' < c' \le n$ are such that $(a, a'), (b, b'), (c, c') \in \Arc(\Lambda)$, then $H = 1 + \Span_{\FF_q} \{e_{ab}, e_{bc}, e_{ac}\}$ is a subgroup of $S$ isomorphic to $\UT_3(q)$. Since $1 + \FF_q e_{ac}$ is the commutator subgroup of $H$, we see that $\phi_{ac}$ is the trivial character, so $N_{\Lambda, \mu(n)-k}(q) \le q^{\abs{\Cr(\Lambda)} - 1} = q^{\ell(\Lambda)+k-m-1}$.

    Finally, if $\Lambda$ is $3$-noncrossing but has a $2$-chain, then \autoref{thm:3_noncrossing_N} gives $N_{\Lambda, \mu(n) - k}(q) = 0$.
\end{proof}

\section{Small degrees}\label{sec:small_deg}

In this section, we prove \autoref{thm:small_degree}.

\begin{lemma}\label{lem:n_max_chains_le}
    For any set partition $\Lambda \vdash [n]$, we have $m(\Lambda) \le d(\Lambda) - \abs{\Cr(\Lambda)}$. Equality holds if and only if for all $(i, j) \in \Arc(\Lambda)$ and $i < r < j$, there exists $1 \le s \le n$ such that either
    \begin{enumerate}[label=(\roman*)]
        \item $(s, r) \in \Arc(\Lambda)$ and $s < i < r < j$; or
        \item $(r, s) \in \Arc(\Lambda)$ and $i < r < j < s$.
    \end{enumerate}
\end{lemma}
\begin{proof}
    Note that
    \begin{align*}
        \abs{\Cr(\Lambda)} &= \# \{(i, r, j) \mid 1 \le i < r < j \le n, (i, j) \in \Arc(\Lambda), (i, r) \in \Cr(\Lambda)\}, \\
        d(\Lambda) &= \# \{(i, r, j) \mid 1 \le i < r < j \le n, (i, j) \in \Arc(\Lambda)\}.
    \end{align*}
    Thus,
    \begin{equation}\label{eqn:d_minus_cr}
        d(\Lambda) - \abs{\Cr(\Lambda)}
        = \# \{(i, r, j) \mid 1 \le i < r < j \le n, (i, j) \in \Arc(\Lambda), (i, r) \notin \Cr(\Lambda)\}.
    \end{equation}
    We can define a map from the set of maximal chains of $\Lambda$ to the set in \eqref{eqn:d_minus_cr} by sending a maximal chain $1 \le i_0 < i_1 < \cdots < i_{k+2} \le n$ to $(i_k, i_{k+1}, i_{k+2})$. This map is injective, proving the inequality.

    Equality holds if and only if the map defined above is surjective, which is easily seen to be equivalent to the statement in the lemma.
\end{proof}

\begin{lemma}\label{lem:N_le}
    Assume that $p \ge n$. Let $\Lambda \vdash [n]$ be a set partition. Then for $e \ge 0$, we have $N_{\Lambda, e}(q) \le q^e$.
\end{lemma}
\begin{proof}
    By \autoref{prop:minimal_degree_constituent}, we may assume that $e \ge d(\Lambda) - \frac{1}{2}\left(\abs{\Cr(\Lambda)} + m(\Lambda)\right)$. By \autoref{lem:n_max_chains_le}, we have
    \begin{equation*}
        e \ge d(\Lambda) - \frac{1}{2}\left(\abs{\Cr(\Lambda)} + m(\Lambda)\right) \ge \frac{1}{2} \left(\abs{\Cr(\Lambda)} + m(\Lambda)\right) \ge m(\Lambda).
    \end{equation*}
    By \autoref{thm:N_lambda_le}, we have $N_{\Lambda, e}(q) \le N_\Lambda(q) \le q^{m(\Lambda)} \le q^e$ as required.
\end{proof}

Set partitions $\Lambda \vdash [n]$ with at most $2$ parts correspond bijectively to compositions of $n$ as follows: Let $\lambda_1 \in \Lambda$ be the part containing $1$. Then there is a unique composition $\rho = (\rho_1, \ldots, \rho_l)$ of $n$ such that
\begin{equation*}
    \lambda_1 = \bigcup_{i \ge 0} \left\{\rho_1 + \cdots + \rho_{2i} + 1, \ldots, \rho_1 + \cdots + \rho_{2i+1} \right\}.
\end{equation*}
We call $\rho$ the \emph{type} of $\Lambda$ and write $\Type(\Lambda) = \rho$.

The next lemma characterizes the set partitions which contribute to the asymptotics.
\begin{lemma}\label{lem:small_characterization}
    Let $\Lambda \vdash [n]$ be a set partition with $\ell(\Lambda) = 2$, and let $1 \le e \le \frac{n}{2} - 1$. Then the following are equivalent:
    \begin{enumerate}[label=(\roman*)]
        \item $\Lambda$ does not contain $2$-chains and $\abs{\Cr(\Lambda)} = d(\Lambda) - \abs{\Cr(\Lambda)} = e$; and
        \item $\Type(\Lambda) = (k, 1, \underbrace{2, \ldots, 2}_{e-1}, 1, n-2e-k)$ for some $1 \le k \le n-2e-1$.
    \end{enumerate}
\end{lemma}

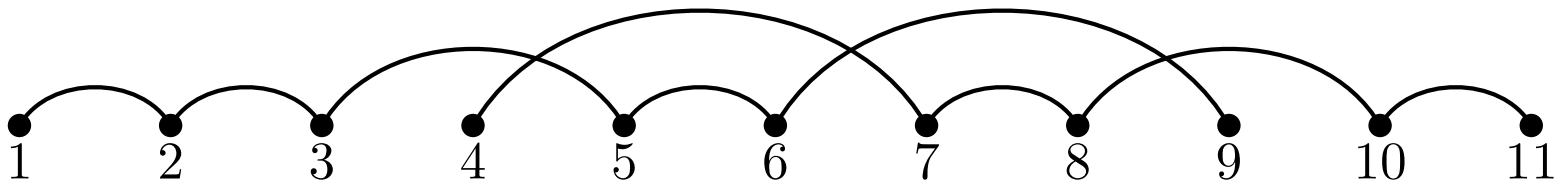
\begin{figure}[htb!]
    \centering
    \begin{tikzpicture}
        \draw[thick] (1,0) to[out=60, in=120] (2,0);
        \draw[thick] (2,0) to[out=60, in=120] (3,0);
        \draw[thick] (3,0) to[out=60, in=120] (5,0);
        \draw[thick] (4,0) to[out=60, in=120] (7,0);
        \draw[thick] (5,0) to[out=60, in=120] (6,0);
        \draw[thick] (6,0) to[out=60, in=120] (9,0);
        \draw[thick] (7,0) to[out=60, in=120] (8,0);
        \draw[thick] (8,0) to[out=60, in=120] (10,0);
        \draw[thick] (10,0) to[out=60, in=120] (11,0);
        \foreach \i in {1,...,11} {
            \draw (\i,0) circle (2pt) [fill=black] node[below] {\i};
        }
    \end{tikzpicture}
    \caption{A set partition $\Lambda \vdash [11]$ with $\Type(\Lambda) = (3, 1, 2, 2, 1, 2)$, satisfying the equivalent conditions of \autoref{lem:small_characterization} with $e = 3$.}
\end{figure}

\begin{proof} (ii) $\Rightarrow$ (i): It is not hard to show that if $\Lambda$ satisfies (ii), then $\abs{\Cr(\Lambda)} = e$, $d(\Lambda) = 2e$, and that there are no $2$-chains.

    \noindent (i) $\Rightarrow$ (ii): Assume that $\Lambda$ satisfies (i). Let $1 \le k \le n$ be maximal such that $\{1, \ldots, k\}$ is contained in a part of $\Lambda$. Similarly, let $1 \le l \le n$ be minimal such that $\{l, \ldots, n\}$ is contained in a part of $\Lambda$. Write $\Lambda = \{X, Y\}$. From the proof of \autoref{lem:balanced_matching_characterization}, we have
    \begin{align*}
        d(\Lambda)
        &= \max X + \max Y - \min X - \min Y - n + \ell(\Lambda) \\
        &= (l-1) + n - 1 - (k+1) - n + 2 \\
        &= l - k - 1.
    \end{align*}
    Thus, $d(\Lambda) = 2e$ implies $l = 2e+k+1$. It follows that $\Type(\Lambda)$ has the form
    \begin{equation*}
        \Type(\Lambda) = (k, \ldots, n-2e-k),
    \end{equation*}
    where the middle terms are to be determined.

    Since $m(\Lambda) = \abs{\Cr(\Lambda)}$, we have equality in \autoref{lem:n_max_chains_le}. It follows that the second and second-to-last terms of $\Type(\Lambda)$ are equal to $1$, i.e.
    \begin{equation*}
        \Type(\Lambda) = (k, 1, \ldots, 1, n-2e-k).
    \end{equation*}
    Since $\Lambda$ does not have $2$-chains, there cannot be a $1$ in the remaining unidentified terms. There cannot be a term of at least $3$ either, otherwise $\Lambda$ would have the following subdiagram in its standard representation:
    
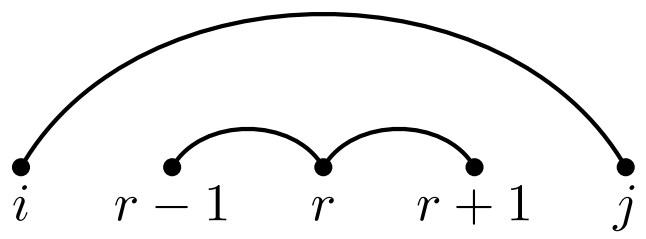
\begin{center}
        \begin{tikzpicture}[every node/.style={text height=1.5ex, text depth=0.25ex}]
            \draw[thick] (1,0) to[out=60, in=120] (5,0);
            \draw[thick] (2,0) to[out=60, in=120] (3,0);
            \draw[thick] (3,0) to[out=60, in=120] (4,0);
            \draw (1,0) circle (1.5pt) [fill=black] node[below] {$i$};
            \draw (2,0) circle (1.5pt) [fill=black] node[below] {$r-1$};
            \draw (3,0) circle (1.5pt) [fill=black] node[below] {$r$};
            \draw (4,0) circle (1.5pt) [fill=black] node[below] {$r+1$};
            \draw (5,0) circle (1.5pt) [fill=black] node[below] {$j$};
        \end{tikzpicture}
    \end{center}
    This would contradict the equality case in \autoref{lem:n_max_chains_le}. Thus the remaining terms must all be $2$s, and there are $e-1$ of them.
\end{proof}

\autoref{thm:small_degree} follows from \eqref{eqn:N_n_e_decomposition} and the following lemma:
\begin{lemma}
    Assume that $p \ge n$. Let $\Lambda \vdash [n]$ and $1 \le e \le \frac{n}{2} - 1$. Then
    \begin{enumerate}[label=(\roman*)]
        \item if $\Lambda$ is of the form in \autoref{lem:small_characterization} (ii), then $N_{\Lambda, e}(q) = q^e$;
        \item otherwise, $N_{\Lambda, e}(q) \le q^{e+\ell(\Lambda)-3}$.
    \end{enumerate}
\end{lemma}
\begin{proof}
    If $\ell(\Lambda) = 1$, then a supercharacter of shape $\Lambda$ is linear, so $N_{\Lambda, e}(q) = 0$. If $\ell(\Lambda) \ge 3$, then by \autoref{lem:N_le}, $N_{\Lambda, e}(q) \le q^e \le q^{e+\ell(\Lambda)-3}$.

    Now assume that $\ell(\Lambda) = 2$. We necessarily have that $\Lambda$ is $3$-noncrossing, so \autoref{thm:3_noncrossing_N} applies. If $N_{\Lambda, e}(q) > q^{e-1}$, then
    \begin{equation*}
        m(\Lambda) \ge m_\mathrm{odd}(\Lambda) \ge e = d(\Lambda) - \abs{\Cr_\mathrm{odd}(\Lambda)} \ge d(\Lambda) - \abs{\Cr(\Lambda)}.
    \end{equation*}
    By \autoref{lem:n_max_chains_le}, all the inequalities are equalities. In particular, $\abs{\Cr_\mathrm{odd}(\Lambda)} = \abs{\Cr(\Lambda)}$ implies that $\Lambda$ does not contain $2$-chains, so $\abs{\Cr(\Lambda)} = m(\Lambda) = e$. By \autoref{lem:small_characterization}, we are in case (i), and we see that $N_{\Lambda, e}(q) = q^e$ by \autoref{thm:3_noncrossing_N}.
\end{proof}

\begin{remark}
    If \autoref{conj:minimal_degree_constituent} holds, then \autoref{conj:small_degree} follows from the previous arguments. In any case, for arbitrary characteristic, we have the lower bound
    \begin{equation*}
        N_{n,e}(q) \ge (n-2e-1) (q-1)^{n-2} q^e
    \end{equation*}
    for $1 \le e \le \frac{n}{2}-1$.
\end{remark}

\begin{remark}\label{rem:intermediate_degrees}
    It is not true in general that, for intermediate $e$, i.e.~those not covered by either \autoref{thm:large_degree} or \autoref{thm:small_degree}, the only set partitions $\Lambda$ which contribute to the asymptotics of $N_{n, e}(q)$ in \eqref{eqn:N_n_e_decomposition} are $3$-noncrossing. This already fails for $n=6$ and $e=3$ with the $3$-crossing $\Lambda = \{\{1,4\},\{2,5\},\{3,6\}\}$.
\end{remark}

\section{Arbitrary degree}\label{sec:arbitrary_degree}

In this section, we give the proof of \autoref{prop:arbitrary_degree}, modulo some results of a purely combinatorial nature, proved in the companion paper \cite{lim2026maximizing}, which we restate here without proof.

In the case of large degrees and small degrees (in large characteristic), we have seen that only $3$-noncrossing set partitions contribute to the asymptotics in \eqref{eqn:N_n_e_decomposition}. Summing \eqref{eqn:N_n_e_decomposition} over $e \ge 0$, we get
\begin{equation*}
    N_{n}(q) = \sum_{\Lambda \vdash [n]} (q-1)^{\abs{\Arc(\Lambda)}} N_{\Lambda}(q).
\end{equation*}
Our conjecture is that, as before, only $3$-noncrossing set partitions $\Lambda \vdash [n]$ contribute to the asymptotics of the right-hand side.

Recall the definitions of $\nu(n)$ and $K_n$ from the introduction. In view of \autoref{thm:3_noncrossing_N}, we are led to consider the maximum of $\abs{\Arc(\Lambda)} + m_\mathrm{odd}(\Lambda)$ over $3$-noncrossing set partitions $\Lambda$:
\begin{proposition}[\protect{\cite[Theorem 1.2]{lim2026maximizing}}]\label{prop:max_arc_plus_m}
    Let $n \ge 1$. For any $3$-noncrossing set partition $\Lambda \vdash [n]$, we have
    \begin{equation*}
        \abs{\Arc(\Lambda)} + m_\mathrm{odd}(\Lambda) \le \abs{\Arc(\Lambda)} + m(\Lambda) \le \nu(n).
    \end{equation*}
\end{proposition}

Call a set partition $\Lambda \vdash [n]$ \emph{extremal} if it is $3$-noncrossing and has $\abs{\Arc(\Lambda)} + m_\mathrm{odd}(\Lambda) = \nu(n)$.

\begin{proposition}[\protect{\cite[Theorem 1.3]{lim2026maximizing}}]\label{prop:K_interpretation}
    For $n \ge 1$, $K_n$ is the number of extremal set partitions $\Lambda \vdash [n]$.
\end{proposition}

\autoref{prop:arbitrary_degree} now follows easily from our results:
\begin{proof}[Proof of \autoref{prop:arbitrary_degree}]
    \autoref{thm:3_noncrossing_N} and \autoref{prop:K_interpretation} imply that for $n \ge 1$,
    \begin{equation*}
        N_n(q)
        \ge \sum_{\substack{\Lambda \vdash [n] \\ \Lambda \text{ extremal}}} (q-1)^{\abs{\Arc(\Lambda)}} N_{\Lambda}(q)
        = \sum_{\substack{\Lambda \vdash [n] \\ \Lambda \text{ extremal}}} (q-1)^{\abs{\Arc(\Lambda)}} q^{m_\mathrm{odd}(\Lambda)}
        \ge K_n (q-1)^{\nu(n)},
    \end{equation*}
    as required.
\end{proof}

In order to prove \autoref{conj:arbitrary_degree}, it remains to show:
\begin{conjecture}\label{conj:3_crossing}
    If $\Lambda \vdash [n]$ is a $3$-crossing set partition, then $N_\Lambda(q) = o\left(q^{\nu(n) - \abs{\Arc(\Lambda)}}\right)$.
\end{conjecture}

That $\Lambda$ is $3$-crossing implies that $S/N$ is nonabelian, in the notation of \autoref{sec:supercharacter_thy}. The direct analog of \autoref{lem:large_degree_bound} (ii) does not hold, as the next example demonstrates, making \autoref{conj:arbitrary_degree} more difficult than \autoref{thm:large_degree}.
\begin{example}
    Let $\Lambda = \{\{1,4,5,8\},\{2,6\},\{3,7\}\} \vdash [8]$. Then
    \begin{equation*}
        N_{\Lambda, e}(q) = \begin{cases}
            q^3 & \text{if } e = 5, \\
            q^3-q & \text{if } e = 6, \\
            0 & \text{otherwise}. \\
        \end{cases}
    \end{equation*}
    Thus, $N_\Lambda(q) = 2q^3 - q$. On the other hand, $\nu(8) - \abs{\Arc(\Lambda)} = 9 - 5 = 4$. We see that \autoref{conj:3_crossing} holds in this case, although $N_\Lambda(q) \not\le q^{\nu(n) - \abs{\Arc(\Lambda)} - 1}$.
\end{example}

Using coadjoint orbits for $p \ge n$, it is possible to write down a set of linear or quadratic polynomials with integer coefficients for each $\Lambda \vdash [n]$, such that $N_\Lambda(q)$ is the cardinality of their vanishing locus over $\FF_q$. We leave bounding this cardinality as a subject for further investigation.

\section*{Acknowledgements}

The author thanks Charlotte Chan for suggesting this topic and for comments on a draft of this paper. He also thanks Eric Marberg for helpful discussions. An extended abstract of this work was previously submitted to FPSAC 2026; the author thanks the anonymous reviewers for their comments and feedback.

\section*{AI/tool usage statement}

Much of this work was conducted in the summer of 2025. SageMath \cite{sagemath} was used to perform calculations. AI assistance was used in the proof of \autoref{lem:rank_ge} and for results in the companion paper \cite{lim2026maximizing}; all other results obtained here are proved by the author. AI was also used for proofreading and help with programming. Further details are available upon request.

\printbibliography

\end{document}